\documentclass[12pt]{amsart}
\usepackage{amsfonts}
\usepackage{amsmath}
\usepackage{amssymb}
\usepackage{graphicx}
\usepackage{url}
\usepackage{booktabs}
\usepackage[margin=2.6cm]{geometry}
\def\a{\alpha}       \def\b{\beta}

\def\f{\varphi}      \def\p{\psi}         \def\z{\zeta}

\def\D{{\mathbb D}}  
  
\def\R{{\mathbb R}}

\def\ck{{\mathcal K}}    \def\cp{{\mathcal P}}

\def\({\left(}       \def\){\right)}
\def\pd{\partial}

\newtheorem{lem}{\sc Lemma}
\newtheorem{thm}{\sc Theorem}

\newtheorem{other}{\sc Theorem}                   % Other papers' theorems
\newenvironment{pf}{\noindent{\textit{Proof. }}}{$\Box$ }
\newenvironment{Pf}{\noindent{\textit{Proof of}}}{$\Box$ }

\begin{document}
\title[The Schwarz $P$, $D$ and Gyroid surfaces as harmonic mappings]{The Schwarz $P$, $D$ and Gyroid surfaces\\ as harmonic mappings}

\author[R. Hern\'andez]{Rodrigo Hern\'andez}
\address{Facultad de Ingenier\'{\i}a y Ciencias, Universidad Adolfo Ib\'a\~nez. Av. Padre Hurtado 750, Vi\~na del Mar, Chile.}
\email{rodrigo.hernandez@uai.cl}

\date{\today}

\begin{abstract}
The Schwarz $P$ and $D$ surfaces and the Gyroid are widely used as models of porous materials, where they are usually replaced by level sets of trigonometric sums that are not minimal. We describe the exact surfaces by means of harmonic mappings of the unit disk. Seen along a fourfold or a threefold axis, their central patches project onto explicit mappings $f_\mu=H+\mu\overline G$, where $\mu$ labels the associate family, the dilatation gives the tilt of the normal, and the flat points lie on the unit circle. We prove that these mappings are stable harmonic close-to-convex, also for the tetragonal and rhombohedral deformations of the surfaces. Hence every patch is a graph, although none of the projected domains is convex and Krust's theorem does not apply. We show that the Becker type criterion of Hern\'andez and Mart\'in holds for the cubic surfaces and is saturated exactly at the flat points. Finally, we give the scale of the patches in terms of the lattice parameter and compare the exact $P$ surface with its nodal approximation, whose Gaussian curvature at the saddle points is more than twice the exact value.
\end{abstract}

\maketitle

\section*{Introduction}

Triply periodic minimal surfaces, and in particular the Schwarz Primitive ($P$) and Diamond ($D$) surfaces and Schoen's Gyroid ($G$) \cite{Sch}, are standard models for porous scaffolds and other architected materials. In that setting the surfaces are rarely generated from their exact description. They are replaced by level sets of short trigonometric sums, the nodal approximations \cite{vSN, GBMK}, which have the right topology and symmetries but are not minimal. For instance, the mean curvature of the level set $\cos x+\cos y+\cos z=0$ that replaces the $P$ surface equals, up to sign,
\[
\frac{3\cos x\cos y\cos z}{2\,(\sin^2x+\sin^2y+\sin^2z)^{3/2}}
\]
(see \cite{MRMVH}), and its absolute value is $1/(2\sqrt6)$ at the point $(0,2\pi/3,2\pi/3)$. Since curvature has been proposed as a design variable for such scaffolds \cite{Blanquer, Yang}, it is natural to ask how the exact surfaces can be described and handled. The purpose of this paper is to show that the theory of planar harmonic mappings gives a simple and explicit answer.
\par\smallskip
A complex-valued harmonic function $f$ in the unit disk $\D$ can be written as $f=h+\overline g$, where $h$ and $g$ are analytic in $\D$. By a theorem of Lewy \cite{Lewy}, $f$ is locally univalent and orientation-preserving if and only if $h'\neq 0$ and the dilatation $\omega=g'/h'$ maps $\D$ into itself. If, in addition, $\omega$ is the square of an analytic function, then $f$ is the vertical projection of a minimal surface given in conformal coordinates, and every minimal surface arises locally in this way (see \cite{Dur-harm}).
\par\smallskip
The surfaces $D$, $P$ and $G$ belong to a single associate family. We show in Section~\ref{sec-family} that, when the vertical direction is a fourfold axis of the cubic lattice, the projections of their central patches are, after a normalization, the mappings
\begin{equation}\label{eq-family}
f_\mu=H+\mu\,\overline{G}\,,\quad |\mu|=1\,,
\end{equation}
where $H$ and $G$ are the analytic functions in $\D$ with $H(0)=G(0)=0$ and
\begin{equation}\label{eq-data}
H'(z)=\frac{1}{\sqrt{(1-z^4)(1-c^4z^4)}}\,,\quad G'(z)=-c\,z^2H'(z)\,,\quad z\in\D\,,
\end{equation}
with $c=2-\sqrt3=\tan15^\circ$. The values $\mu=1$, $\mu=e^{-2i\theta_G}$ and $\mu=-1$ give $D$, $G$ and $P$, respectively, where $\theta_G\approx38.01^\circ$ is the Bonnet angle of the Gyroid, and the points $\pm1$, $\pm i$ correspond to flat points of the surface. The remaining values $c\in(0,1)$ correspond to the tetragonal deformations of the surfaces \cite{CK}. When the vertical direction is a threefold axis, the patch is centred at a flat point and the corresponding data are
\begin{equation}\label{eq-data3}
H'(z)=\frac{1}{\sqrt{(1-z^6)(1+c^3z^6)}}\,,\quad G'(z)=-c\,z^4H'(z)\,,\quad z\in\D\,,
\end{equation}
with $c=1/2$ for the cubic surfaces and $0<c\le1$ for their rhombohedral deformations \cite{FH99}. Throughout, the square roots are the analytic branches equal to $1$ at the origin.
\par\smallskip
Following \cite{HM-stable}, a sense-preserving harmonic mapping $f=h+\overline g$ is \emph{stable harmonic univalent} (resp. \emph{stable harmonic close-to-convex}) if all the mappings $h+\mu\overline g$, $|\mu|=1$, are univalent (resp. close-to-convex) in $\D$. For the surfaces, this means that the patches of all the members of the associate family are graphs.

\begin{thm}\label{thm-ctc}
Let $c\in(0,1)$ and let $f=H+\overline G$ be defined by \eqref{eq-data}.
\begin{itemize}
\item[(i)] The mapping $f$ is stable harmonic close-to-convex in $\D$. In particular, every $f_\mu$ in \eqref{eq-family} is univalent and maps $\D$ onto a close-to-convex domain.
\item[(ii)] None of the domains $f_\mu(\D)$, $|\mu|=1$, is convex.
\end{itemize}
\end{thm}

\begin{thm}\label{thm-three}
Let $c\in(0,1]$ and let $f=H+\overline G$ be defined by \eqref{eq-data3}.
\begin{itemize}
\item[(i)] The mapping $f$ is stable harmonic close-to-convex in $\D$.
\item[(ii)] If $c<1$, none of the domains $f_\mu(\D)$, $|\mu|=1$, is convex.
\end{itemize}
\end{thm}

Hence the central patches of $D$, $G$ and $P$, in both charts, are graphs over the explicit domains $f_\mu(\D)$ shown in Figure~\ref{fig-patches}. Graph properties of associate surfaces are classically derived from Krust's theorem: if a minimal surface is a graph over a convex domain, then so are all its associate surfaces \cite[p.~122]{DHS}. In the language of harmonic mappings this corresponds to the theorem of Clunie and Sheil-Small on mappings onto convex domains \cite{C-SS}. By part (ii) of Theorems~\ref{thm-ctc} and~\ref{thm-three}, this argument is not available here; stable close-to-convexity takes the place of convexity. The proofs rest on Kaplan's characterization of close-to-convex functions \cite{Kaplan}.
\par\smallskip
Our third result concerns the pre-Schwarzian derivative of harmonic mappings introduced in \cite{HM-pre}, which for $f=h+\overline g$ with dilatation $\omega$ is
\[
P_f=\frac{\pd}{\pd z}\log J_f=\frac{h''}{h'}-\frac{\overline\omega\,\omega'}{1-|\omega|^2}\,,
\]
and the following extension of Becker's univalence criterion.

\begin{other}[\cite{HM-pre}]\label{thm-HM}
Let $f=h+\overline g$ be a sense-preserving harmonic mapping in $\D$ with dilatation $\omega$. If
\begin{equation}\label{eq-becker}
B_f(z)=(1-|z|^2)\,|zP_f(z)|+\frac{|z\omega'(z)|\,(1-|z|^2)}{1-|\omega(z)|^2}\le 1\,,\quad z\in\D\,,
\end{equation}
then $f$ is univalent in $\D$. The constant $1$ is sharp.
\end{other}

Since $B_f$ does not change if $g$ is replaced by $\mu g$, $|\mu|=1$, condition \eqref{eq-becker} is a criterion for stable univalence.

\begin{thm}\label{thm-becker}
Let $c^*=0.70796278\ldots$ be the unique root in $(0,1)$ of the polynomial $3c^4+4c^3-4c^2+4c-3$, and let $f=H+\overline G$ be defined by \eqref{eq-data}.
\begin{itemize}
\item[(i)] If $0<c\le c^*$, then $B_f(z)<1$ for all $z\in\D$ and $\sup_{z\in\D}B_f(z)=1$. Moreover, if $B_f(z_n)\to 1$, then the distance from $z_n$ to the set $\{\pm1,\pm i\}$ tends to zero.
\item[(ii)] If $c^*<c<1$, then $B_f(r)>1$ for all $r<1$ sufficiently close to $1$.
\end{itemize}
\end{thm}

Thus the criterion holds for $D$, $G$ and $P$, where $c=\tan15^\circ$, and it is saturated precisely where the Gaussian curvature vanishes. In geometric terms, \eqref{eq-becker} holds if and only if the normal at the flat points makes an angle of at most $\arccos\frac{1-c^*}{1+c^*}\approx 80.2^\circ$ with the normal at the centre of the patch; for the cubic surfaces this angle is $\arccos(1/\sqrt3)\approx54.7^\circ$.
\par\smallskip
The paper is organized as follows. Section~\ref{sec-family} derives the two charts and relates the harmonic mappings to the geometry of the surfaces. Theorems~\ref{thm-ctc} and~\ref{thm-three} are proved in Section~\ref{sec-ctc}, and Theorem~\ref{thm-becker} in Section~\ref{sec-becker}. In Section~\ref{sec-scale} we express the patches in terms of the lattice parameter and compare the exact $P$ surface with its nodal approximation.

\section{The surfaces as harmonic mappings}\label{sec-family}

\subsection*{Minimal lifts}
Let $f=h+\overline g$ be a sense-preserving harmonic mapping in a simply connected domain whose dilatation has the form $\omega=q^2$ for some analytic function $q$. Then $f$ lifts to the minimal surface with conformal parametrization $(x_1+ix_2,x_3)$, where $x_1+ix_2=f$ and $x_3$ is the real harmonic function determined, up to an additive constant and a sign, by $(x_3)_z^2=-h'g'$. Writing $p=h'$, the conformal factor of the surface is $|p|(1+|q|^2)$, the unit normal makes with the vertical direction an angle $\f$ with $\tan(\f/2)=|q|$, and the Gaussian curvature is
\begin{equation}\label{eq-curvature}
\ck=-\frac{4|q'|^2}{|p|^2(1+|q|^2)^4}
\end{equation}
(see \cite{Dur-harm}). The surfaces that lift $e^{i\theta}h+\overline{e^{i\theta}g}$, $\theta\in\R$, form the associate (Bonnet) family; they are isometric and have the same Gauss map. Thus the parameter $\mu=e^{-2i\theta}$ plays the role of the Bonnet angle, the dilatation that of the Gauss map, and the univalence of $h+\mu\overline g$ means that the corresponding surface is a graph.

\subsection*{The fourfold chart}
Fix $\lambda<-2$ and consider the Weierstrass function $R_\theta(z)=e^{i\theta}(1+\lambda z^4+z^8)^{-1/2}$ together with a Gauss map equal to $z$ in a stereographic coordinate. For $\lambda=-14$, the values $\theta=0^\circ$, $\theta=90^\circ$ and $\theta=\theta_G\approx 38.01^\circ$ give the $D$, $P$ and $G$ surfaces \cite{GK}, and for general $\lambda$ the values $\theta=0^\circ$ and $\theta=90^\circ$ give their tetragonal deformations \cite{CK}. Up to a rigid motion and the choice of orientation, the surface of parameter $\theta$ is the lift of
\begin{equation}\label{eq-ftheta}
f_\theta=e^{i\theta}h+\overline{e^{i\theta}g}\,,\qquad
h'(z)=\frac{1}{2\sqrt{1+\lambda z^4+z^8}}\,,\qquad g'(z)=-z^2h'(z)\,,
\end{equation}
with height $x_3={\rm Re\,}\{e^{i\theta}\int_0^z w\,(1+\lambda w^4+w^8)^{-1/2}\,dw\}$. We use the associate family only locally; no claim is made about the period conditions for arbitrary values of the parameters.
\par\smallskip
Let $c\in(0,1)$ be defined by $c^2+c^{-2}=-\lambda$, so that $c=2-\sqrt3$ for $\lambda=-14$. Then $1+\lambda z^4+z^8$ vanishes exactly when $z^4=c^{\pm 2}$, and $h$ and $g$ are single-valued analytic functions in $|z|<\sqrt c$, the largest disk centred at the origin free of these branch points. We call \emph{central patch} the piece of surface parametrized by this disk. The four branch points on $|z|=\sqrt c$ correspond to regular flat points of the continued surface: near such a point $z_0$, the coordinate $z-z_0=\xi^2$ removes the square-root singularity of the Weierstrass data, the Gauss map has zero derivative at $\xi=0$, and \eqref{eq-curvature} gives zero curvature there. Since
\[
1+\lambda c^2\z^4+c^4\z^8=(1-\z^4)(1-c^4\z^4)\,,
\]
the functions $H(\z)=\tfrac{2}{\sqrt c}\,h(\sqrt c\,\z)$ and $G(\z)=\tfrac{2}{\sqrt c}\,g(\sqrt c\,\z)$ are analytic in $\D$ and satisfy \eqref{eq-data}. Therefore, up to a positive factor and a rotation, the projection of the central patch of the surface of parameter $\theta$ is the mapping $f_\mu$ in \eqref{eq-family} with $\mu=e^{-2i\theta}$. In the same normalization the height is
\begin{equation}\label{eq-height}
X_3(\z)=2\sqrt c\ {\rm Re\,}\{e^{i\theta}\,T(\z)\}\,,\qquad
T(\z)=\int_0^{\z}tH'(t)\,dt=\frac12\int_0^{\z^2}\frac{du}{\sqrt{(1-u^2)(1-c^4u^2)}}\,,
\end{equation}
an elliptic integral of the first kind of modulus $c^2$. The functions $H$, $G$ and $T$ extend continuously to $\overline{\D}$. Moreover, $f_\mu(iz)=if_\mu(z)$ and $X_3(iz)=-X_3(z)$: the vertical line through the centre of the patch is a fourfold rotoreflection axis.
\par\smallskip
The dilatation of $f_\mu$ has modulus $c|z|^2$. Hence every $f_\mu$ is $K$-quasiregular with $K=(1+c)/(1-c)$, and by Theorem~\ref{thm-ctc} it is a $K$-quasiconformal homeomorphism onto its image. On the surface, $q(z)=i\sqrt c\,z$, so that the angle $\f$ between the normal and the vertical satisfies
\[
\cos\f=\frac{1-c|z|^2}{1+c|z|^2}\ge\frac{1-c}{1+c}\,,
\]
with equality on $|z|=1$. For the cubic surfaces $K=\sqrt 3$: the normal at the centre of the patch points along an edge of the cubic lattice, and at a flat point along a body diagonal. Finally, \eqref{eq-curvature} and \eqref{eq-data} give
\begin{equation}\label{eq-K}
\ck(z)=-\frac{4c\,|1-z^4|\,|1-c^4z^4|}{(1+c|z|^2)^4}\,,\quad z\in\D\,,
\end{equation}
which is independent of $\mu$ and vanishes on $\overline{\D}$ exactly at $\pm1$, $\pm i$. Thus corresponding points of $D$, $G$ and $P$ have the same Gaussian curvature and the same area element $|H'(z)|^2(1+c|z|^2)^2\,dx\,dy$.

\subsection*{The threefold chart}
The rhombohedral deformations of $P$ and $D$ form the rPD family, with Weierstrass function
\[
R_t(z)=\big[z\,(z^3-t^3)(z^3+t^{-3})\big]^{-1/2}\,,\quad t>0\,,
\]
and Gauss map $z$; the $D$ and $P$ surfaces correspond to $t=1/\sqrt2$ and $t=\sqrt2$ \cite{FH99, Chen}. The vertical direction is now a threefold axis, and the origin is a branch point, that is, a flat point with vertical normal. In the local coordinate $\xi$ with $z=\xi^2$ the Gauss map is $\xi^2$ and the Weierstrass differential
\[
R_t(z)\,dz=\frac{2\,d\xi}{\sqrt{(\xi^6-t^3)(\xi^6+t^{-3})}}
\]
is regular at the origin. Assume that $t\le1$; the case $t>1$ reduces to this one by the rotation $z\mapsto e^{i\pi/3}z$, which replaces $t$ by $1/t$. As before, up to constant factors and unimodular constants that only change $\mu$, the surfaces of the associate family are the lifts of $h+\mu\overline g$ with $h'(\xi)=[(1-\xi^6/t^3)(1+t^3\xi^6)]^{-1/2}$ and $g'=-\xi^4h'$. The branch points nearest to the origin lie on $|\xi|=\sqrt t$. Setting $\xi=\sqrt t\,\z$ we obtain \eqref{eq-data3} with $c=\min\{t^2,t^{-2}\}$, and the height
\[
X_3(\z)=2\sqrt c\ {\rm Re\,}\Big\{\nu\int_0^{\z}t^2H'(t)\,dt\Big\}\,,\qquad \nu^2=\overline\mu\,.
\]
The patch is bounded by the six flat points $\z^6=1$, and the cubic surfaces correspond to $c=1/2$. In this case $K=(1+c)/(1-c)=3$: the normals at the centre and at the boundary flat points are body diagonals of the cubic lattice, which make an angle $\arccos(1/3)$. For $\mu=-1$ the height vanishes at the six boundary flat points, which are therefore coplanar with the centre, and for $\mu=1$ their heights alternate in sign; these are the $D$ and $P$ surfaces, respectively, and the Gyroid corresponds to $\mu=-e^{-2i\theta_G}$.
% AUTHOR CHECK: identification mu=-1 <-> D, mu=1 <-> P in the threefold chart. It was checked numerically that for mu=1 the ratio height/horizontal distance of the boundary flat points is 1/sqrt(2), as for the simple cubic arrangement of the flat points of P, and that it is 0 for mu=-1 (face-centred cubic arrangement for D).
By \eqref{eq-curvature} with $q(\z)=i\sqrt c\,\z^2$,
\[
\ck(\z)=-\frac{16c\,|\z|^2\,|1-\z^6|\,|1+c^3\z^6|}{(1+c|\z|^4)^4}\,,
\]
which vanishes at the centre and at the six boundary flat points.

\begin{figure}[t]
\centering
\includegraphics[width=0.95\textwidth]{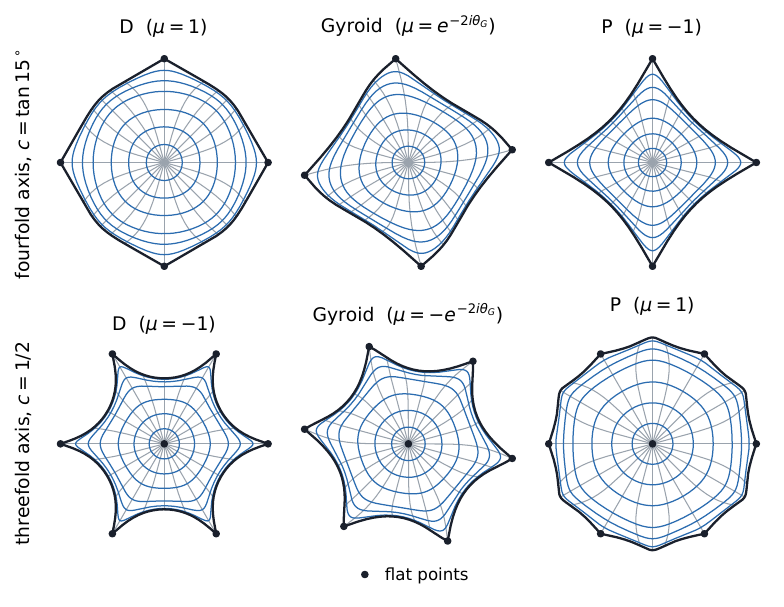}
\caption{Images of concentric circles and radii under $f_\mu=H+\mu\overline G$ for the $D$, Gyroid and $P$ surfaces. Top: fourfold chart \eqref{eq-data}, $c=\tan15^\circ$. Bottom: threefold chart \eqref{eq-data3}, $c=1/2$. The dots are the projections of flat points.}\label{fig-patches}
\end{figure}

\section{The patches are graphs}\label{sec-ctc}

We shall use the following characterization from \cite{HM-stable}.

\begin{other}\label{thm-stable}
Let $f=h+\overline g$ be a sense-preserving harmonic mapping in $\D$. Then $f$ is stable harmonic univalent (resp. stable harmonic close-to-convex) if and only if the analytic functions $h+\mu g$ are univalent (resp. close-to-convex) in $\D$ for all $|\mu|=1$.
\end{other}

We also recall Kaplan's theorem \cite{Kaplan} (see \cite[Theorem~2.18]{Dur-univ}): a locally univalent analytic function $F$ in $\D$ is close-to-convex if and only if
\begin{equation}\label{eq-kaplan}
\int_{\vartheta_1}^{\vartheta_2}{\rm Re\,}\left\{1+\frac{zF''(z)}{F'(z)}\right\}d\vartheta>-\pi\,,\quad z=re^{i\vartheta}\,,
\end{equation}
for all $0<r<1$ and all $\vartheta_1<\vartheta_2$. Since the integral over a full period equals $2\pi$, it is enough to consider $\vartheta_2-\vartheta_1<2\pi$. Both theorems follow from the next lemma, in which
\[
\cp_a(\vartheta)=\frac{1-a^2}{1-2a\cos\vartheta+a^2}\,,\quad 0\le a<1\,,
\]
is the Poisson kernel, so that ${\rm Re\,}\{(1+\z)/(1-\z)\}=\cp_{|\z|}(\arg\z)$ for $\z\in\D$.

\begin{lem}\label{lem-kaplan}
Let $k\ge1$ be an integer, $n=2k+2$, $0<c\le1$, $|b|\le1$ and $|\mu|=1$. Then the analytic function $F$ in $\D$ with $F(0)=0$ and
\[
F'(z)=\frac{1-\mu c\,z^{2k}}{\sqrt{(1-z^n)(1-b\,z^n)}}
\]
is close-to-convex.
\end{lem}

\begin{pf}
The derivative $F'$ does not vanish in $\D$, and
\[
\frac{zF''(z)}{F'(z)}=\frac{n}{2}\,\frac{z^n}{1-z^n}+\frac n2\,\frac{b\,z^n}{1-b\,z^n}-\frac{2k\,\mu c\,z^{2k}}{1-\mu c\,z^{2k}}\,.
\]
Hence, for $z=re^{i\vartheta}$ and $\mu=e^{i\b}$,
\begin{equation}\label{eq-poisson}
{\rm Re\,}\left\{1+\frac{zF''(z)}{F'(z)}\right\}
=\frac{k+1}{2}\Big[\cp_{r^n}(n\vartheta)+\cp_{|b|r^n}(n\vartheta+\arg b)\Big]-k\,\cp_{cr^{2k}}(2k\vartheta+\b)\,.
\end{equation}
Both terms are positive functions of $\vartheta$. The first one has period $2\pi/n=\pi/(k+1)$, the second one has period $\pi/k$, and the integral of each of them over a period equals $\pi$. Let $\vartheta_1<\vartheta_2<\vartheta_1+2\pi$ and write $\vartheta_2-\vartheta_1=\pi x$. The interval $[\vartheta_1,\vartheta_2]$ contains $\lfloor(k+1)x\rfloor$ periods of the first term and is covered by $\lceil kx\rceil$ periods of the second. Therefore
\[
\int_{\vartheta_1}^{\vartheta_2}{\rm Re\,}\left\{1+\frac{zF''(z)}{F'(z)}\right\}d\vartheta\ge\pi\big(\lfloor(k+1)x\rfloor-\lceil kx\rceil\big)\,.
\]
The integer $\lfloor(k+1)x\rfloor-\lceil kx\rceil$ is greater than $((k+1)x-1)-(kx+1)=x-2>-2$, so it is at least $-1$. Finally, the inequality in the last display is strict unless both $(k+1)x$ and $kx$ are integers, in which case $x=1$ and the lower bound equals $\pi$. This proves \eqref{eq-kaplan}.
\end{pf}
\par\smallskip
\begin{Pf} Theorem~\ref{thm-ctc}\,(i) and Theorem~\ref{thm-three}\,(i).
By Theorem~\ref{thm-stable}, it suffices to show that $F_\mu=H+\mu G$ is close-to-convex for every $|\mu|=1$. For the data \eqref{eq-data}, $F_\mu'=H'(1-\mu c\,z^2)$ has the form considered in Lemma~\ref{lem-kaplan} with $k=1$ and $b=c^4$; for the data \eqref{eq-data3}, $F_\mu'=H'(1-\mu c\,z^4)$ has that form with $k=2$ and $b=-c^3$.
\end{Pf}
\par\smallskip
For the fourfold chart, \eqref{eq-poisson} reads
\[
{\rm Re\,}\left\{1+\frac{zF_\mu''(z)}{F_\mu'(z)}\right\}
=\cp_{r^4}(4\vartheta)+\cp_{c^4r^4}(4\vartheta)-\cp_{cr^2}(2\vartheta+\b)\,:
\]
the flat points and the other branch points push the tangent of the image curves forwards, the tilt of the normal pushes it backwards, and the symmetry of the patch keeps the balance above $-\pi$.
\par\smallskip
\begin{Pf} Theorem~\ref{thm-ctc}\,(ii).
Consider the open arc $z=e^{it}$, $0<t<\pi/2$, across which $H$ and $G$ extend analytically. Since $1-e^{4it}=-2i\sin(2t)\,e^{2it}$, the function $A(t)=izH'(z)$ has argument
\[
\a(t)=\frac{3\pi}{4}-\frac12\arg\(1-c^4e^{4it}\)\,,
\quad\text{so that}\quad
\a'(t)=\frac{2c^4(\cos 4t-c^4)}{|1-c^4e^{4it}|^2}\le\frac{2c^4}{1-c^4}\,.
\]
From $G'=-cz^2H'$ we get
\[
\frac{d}{dt}f_\mu(e^{it})=A-\mu c\,e^{-2it}\,\overline A=|A|\,e^{i\a}\(1-c\,e^{i\p}\)\,,\qquad \p=\arg\mu-2t-2\a(t)\,,
\]
which does not vanish. Hence the boundary arc is regular, and the argument $\tau=\a+\arg(1-ce^{i\p})$ of its tangent vector satisfies
\begin{equation}\label{eq-tau}
|1-ce^{i\p}|^2\,\tau'(t)=\a'(t)\,(1-c^2)-2c^2+2c\cos\p\le-\frac{2c^2}{1+c^2}+2c\cos\p\,.
\end{equation}
Moreover,
\[
\p'(t)=-2(1+\a'(t))=-\frac{2(1-c^8)}{|1-c^4e^{4it}|^2}<0\,,
\]
and $\a(0)=\a(\pi/2)=3\pi/4$, so that $\p$ decreases monotonically over an interval of length $\pi$. Therefore $\cos\p<c/(1+c^2)$, and thus $\tau'(t)<0$, for some $t\in(0,\pi/2)$: the boundary arc turns clockwise near $w_0=f_\mu(e^{it})$.

Now, $f_\mu$ extends across the arc as an orientation-preserving local diffeomorphism, since its Jacobian $|H'|^2(1-c^2)$ is positive there, and it is injective in $\D$ by (i). Hence $w_0$ is a boundary point of $f_\mu(\D)$, for otherwise points of $\D$ near $e^{it}$ and points near a preimage of $w_0$ in $\D$ would have common images. Thus the domain contains the points lying immediately to the left of the oriented arc near $w_0$. As the arc bends to the right, the domain has no supporting line at $w_0$, and so it is not convex.
\end{Pf}
\par\smallskip
The inequality \eqref{eq-tau} also explains Figure~\ref{fig-patches}. For $\mu=-1$ one has $\cos\p<0$ along the whole arc, so that the four sides of the image for the $P$ surface are concave. For $\mu=1$ the numerator of $\tau'$ tends to $-2c^2/(1+c^2)$ at the endpoints and equals $2c(1-c)^2(1+c+c^2)/(1+c^4)>0$ at $t=\pi/4$: each side of the image for the $D$ surface is concave near the corners and convex near its midpoint.

\begin{Pf} Theorem~\ref{thm-three}\,(ii).
We argue as in the proof of Theorem~\ref{thm-ctc}\,(ii), now on the arc $z=e^{it}$, $0<t<\pi/3$, with the data \eqref{eq-data3}. The function $A(t)=izH'(z)$ has argument
\[
\a(t)=\frac{3\pi}{4}-\frac t2-\frac12\arg\(1+c^3e^{6it}\)\,,
\quad\text{so that}\quad
\a'(t)=-2+\frac32\,\frac{1-c^6}{|1+c^3e^{6it}|^2}\le-2+\frac32\,\frac{1+c^3}{1-c^3}\,,
\]
and
\[
\frac{d}{dt}f_\mu(e^{it})=A-\mu c\,e^{-4it}\,\overline A=|A|\,e^{i\a}\(1-c\,e^{i\p}\)\,,\qquad \p=\arg\mu-4t-2\a(t)\,.
\]
Hence the argument $\tau=\a+\arg(1-ce^{i\p})$ of the tangent vector satisfies
\[
|1-ce^{i\p}|^2\,\tau'(t)=\a'(t)\,(1-c^2)-4c^2+4c\cos\p\le-\frac{1+c+8c^2+c^3+c^4}{2(1+c+c^2)}+4c\cos\p\,.
\]
Moreover, $\p'(t)=-4-2\a'(t)=-3(1-c^6)/|1+c^3e^{6it}|^2<0$, and the integral of this function over $(0,\pi/3)$ equals $-\pi$. Thus $\p$ decreases monotonically over an interval of length $\pi$, and $\tau'(t)<0$ for some $t\in(0,\pi/3)$. Since the Jacobian $|H'|^2(1-c^2)$ of $f_\mu$ is positive on the arc and $f_\mu$ is injective in $\D$ by (i), the argument given for Theorem~\ref{thm-ctc}\,(ii) shows that $f_\mu(\D)$ is not convex.
\end{Pf}

\section{The Becker type criterion}\label{sec-becker}

The proof of Theorem~\ref{thm-becker} rests on the following elementary lemma.

\begin{lem}\label{lem-concave}
For $0<c<1$, the function
\[
D(s)=\frac{1+2s}{1+s}-\frac{2cs}{1+cs}-\frac{2c^4s^2}{1-c^4s^2}
\]
is strictly concave on $[0,1]$. Moreover, $D(0)=1$, and $D(1)\ge 0$ if and only if $c\le c^*$.
\end{lem}

\begin{pf}
Writing $D(s)=2/(1+cs)-1/(1+s)-2/(1-c^4s^2)+2$, we find
\[
\frac12\,D''(s)=\frac{2c^2}{(1+cs)^3}-\frac{1}{(1+s)^3}-\frac{2c^4(1+3c^4s^2)}{(1-c^4s^2)^3}
\le\frac{2c^2}{(1+cs)^3}-\frac{1}{(1+s)^3}-2c^4\,.
\]
If $c\le 2/5$, then $2c^2(1+s)^3/(1+cs)^3\le 16c^2/(1+c)^3<1$, because $(1+s)/(1+cs)$ increases with $s$ and $16c^2/(1+c)^3$ increases with $c$; hence the right-hand side is negative. If $c>2/5$, the inequality $2c^2y\le 2c^4+y^2/2$ with $y=(1+cs)^{-3}$ reduces the claim to $(1+s)^3<2(1+cs)^6$, which follows from $2^{1/3}(1+2s/5)^2>\tfrac54(1+\tfrac45 s)=\tfrac54+s$. Finally, $D(1)=-p(c)/(2(1-c^4))$, where $p(c)=3c^4+4c^3-4c^2+4c-3$. Since $p'(c)=12c^3+(12c^2-8c+4)>0$, $p(0.7)<0$ and $p(0.71)>0$, the polynomial $p$ has a unique root $c^*$ in $(0,1)$, which lies in $(0.7,0.71)$, and $D(1)\ge0$ if and only if $c\le c^*$.
\end{pf}
\par\smallskip
\begin{Pf} Theorem~\ref{thm-becker}.
Write $s=|z|^2$, $w=z^4$ and $t=|w|=s^2$. A direct computation from \eqref{eq-data} gives
\begin{equation}\label{eq-zP}
zP_f(z)=\frac{2w}{1-w}+\frac{2c^4w}{1-c^4w}-2d\,,\qquad
\frac{|z\omega'(z)|}{1-|\omega(z)|^2}=\frac{2cs}{1-c^2t}\,,
\end{equation}
where $d=c^2t/(1-c^2t)$. On the positive radius $w=t$ all the terms are real and $zP_f(z)\ge0$, since
\[
\frac{t}{1-t}-d=\frac{t(1-c^2)}{(1-t)(1-c^2t)}\ge0\,.
\]
Using the identity
\[
\frac{2c^4t}{1-c^4t}-2d+\frac{2cs}{1-c^2t}=\frac{2c^4s^2}{1-c^4s^2}+\frac{2cs}{1+cs}\,,
\]
we obtain
\begin{equation}\label{eq-radial}
1-B_f(\sqrt s\,)=(1-s)\,D(s)\,,\quad 0\le s<1\,.
\end{equation}
If $c>c^*$, then $D(1)<0$ by Lemma~\ref{lem-concave}, and (ii) follows.
\par\smallskip
Assume now that $c\le c^*$. When $w$ describes the circle $|w|=t>0$, the point $w/(1-w)$ describes the circle with diameter $[-t/(1+t),\,t/(1-t)]$, whose centre is $t^2/(1-t^2)$. The point of this circle farthest from the real number $d$ is the right endpoint of the diameter if $d$ does not exceed the centre, and the left endpoint otherwise. Since the centre minus $d$ equals $t(t-c^2)/((1-t^2)(1-c^2t))$, the first case occurs exactly when $t\ge c^2$.
\par\smallskip
\textbf{Case 1}: $t\ge c^2$. Since also $|c^4w/(1-c^4w)|\le c^4t/(1-c^4t)$, the modulus of $zP_f(z)$ is at most its value at $w=t$. By \eqref{eq-radial} and Lemma~\ref{lem-concave},
\[
B_f(z)\le B_f(\sqrt s\,)=1-(1-s)D(s)<1\,,
\]
because concavity gives $D(s)\ge(1-s)D(0)+sD(1)\ge1-s>0$ for $0\le s<1$.
\par\smallskip
\textbf{Case 2}: $t<c^2$, that is, $s<c$. Now \eqref{eq-zP} gives
\[
B_f(z)\le(1-s)\left(\frac{2s^2}{1+s^2}+\frac{2cs}{1-cs}+\frac{2c^4s^2}{1-c^4s^2}\right)\,.
\]
We bound the three terms separately. First, $s^2(1-s)/(1+s^2)\le 1/9$ on $[0,1]$, because the polynomial $9s^3-8s^2+1$ attains its minimum on this interval at $s=16/27$, where it equals $139/2187>0$; thus the first term is at most $2/9$. Next, the maximum of $s(1-s)/(1-cs)$ on $[0,1]$ is $(1+\sqrt{1-c})^{-2}$, so that the second term is at most $2c(1+\sqrt{1-c})^{-2}<0.6$, since $c<0.71$. Finally, $s^2(1-s)\le 4/27$ shows that the third term is at most $\tfrac{8}{27}\,c^4/(1-c^4)<0.101$. Hence $B_f(z)<0.93$ in this case.
\par\smallskip
It remains to describe the boundary behaviour. All the terms of $(1-s)zP_f(z)$ other than the first, as well as the second term in \eqref{eq-becker}, are bounded by a constant multiple of $1-s$, while the first has modulus $2s^2(1-s)/|1-z^4|$. Hence $B_f(z)\to 0$ when $z$ approaches a boundary point with $z^4\neq 1$, and since $B_f<1$ in $\D$, a sequence along which $B_f$ tends to $1$ can only accumulate at $\pm1$, $\pm i$. On the other hand, $B_f(r)\to 1$ as $r\to 1^-$ by \eqref{eq-radial}. This proves (i).
\end{Pf}
\par\smallskip
For the cubic surfaces the criterion holds with room to spare inside the disk. When $c=\tan 15^\circ$ we have $D(1)=3/2-\sqrt3/4>1=D(0)$, so that $D\ge1$ on $[0,1]$ by concavity and $B_f(r)\le r^2$.
\par\smallskip
The saturation at the flat points reflects the local behaviour of the Weierstrass data. At each $z_0\in\{\pm1,\pm i\}$, the function $H'$ has the form $(z-z_0)^{-1/2}$ times a nonvanishing analytic factor, so that $P_f$ has leading term $-1/(2(z-z_0))$, and along $z=rz_0$ with $r\to1^-$ the quantity $(1-r^2)|zP_f(z)|$ tends to the critical value $1$.

\section{Scale and comparison with the nodal approximation}\label{sec-scale}

We now express the patches of the cubic surfaces in terms of their lattice parameters and compare the exact $P$ surface with its nodal approximation. Throughout this section $c=2-\sqrt3$, the data are \eqref{eq-data}, and $\mathbf K(k)$ is the complete elliptic integral of the first kind of modulus $k$, and we write $\mathbf K=\mathbf K(1/2)\approx1.6858$ and $\mathbf K'=\mathbf K(\sqrt3/2)\approx2.1565$.

\subsection*{Lattice parameters}
Let $L$ be the lattice parameter of the $P$ surface, so that its nodal approximation is $\cos(2\pi x/L)+\cos(2\pi y/L)+\cos(2\pi z/L)=0$. A point of the surface whose normal points along the $x$-axis is $(L/4,0,L/2)$, and the four flat points nearest to it are $(L/4,\pm L/4,L/2\pm L/4)$; they lie at the height of the centre, in agreement with \eqref{eq-height} for $\theta=90^\circ$, at horizontal distance $L\sqrt2/4$. For the $D$ surface with lattice parameter $a$ (space group $Pn\overline3m$; the nodal equation of $D$ has period $2a$)% AUTHOR CHECK: space group and positions of the flat points of D quoted from memory; the identity H(1)+G(1)=sqrt(2c)K(c^2) holds numerically to 12 digits.
, the four flat points lie at horizontal distance $a\sqrt2/4$ from the centre and at heights $\pm a/4$. Since the flat points are the images of $\pm1$, $\pm i$, in the normalization \eqref{eq-data} we get
\begin{equation}\label{eq-lattice}
L_P=2\sqrt2\,\big(H(1)-G(1)\big)=\frac{\mathbf K'}{\sqrt c}\,,\qquad
a_D=2\sqrt2\,\big(H(1)+G(1)\big)=4\sqrt c\,\mathbf K(c^2)=\frac{\mathbf K}{\sqrt c}\,,
\end{equation}
that is, $L_P\approx4.1661$ and $a_D\approx3.2566$. The first equality in each case is the position of the flat points; the remaining ones were checked numerically to twelve digits, and they agree with the lattice parameters $\mathbf K'$ and $\mathbf K$ of $P$ and $D$ in the usual normalization of the Weierstrass integrals \cite{GK}.% AUTHOR CHECK: confirm that [GK] states these two values (2.1565 and 1.6858).
  For the Gyroid, $a_G=2a_D\cos\theta_G\approx5.1315$.
% AUTHOR CHECK: the relation a_G = 2 a_D cos(theta_G) (2.6562 in the usual normalization) is quoted from memory of Gandy--Klinowski; it is consistent with the equality of the areas of the translational units of P, D and G.
Thus the surface with lattice parameter $L$ is obtained from the normalized patch by the homothety of ratio $L/L_P$, $L/a_D$ or $L/a_G$, and by \eqref{eq-K} its Gaussian curvature is
\begin{equation}\label{eq-Kphys}
\ck(z)=-\frac{\kappa}{L^2}\,\frac{|1-z^4|\,|1-c^4z^4|}{(1+c|z|^2)^4}\,,\qquad
\kappa=4\mathbf K'^2,\ \ 4\mathbf K^2,\ \ 16\mathbf K^2\cos^2\theta_G
\end{equation}
for $P$, $D$ and $G$, respectively; numerically, $\kappa\approx18.60$, $11.37$ and $28.22$. The extreme value $-\kappa/L^2$ is attained at the centre of the patch, and the three surfaces have the same distribution of $\ck/\ck_{\min}$ with respect to area.

\subsection*{The exact $P$ surface and its nodal approximation}
With the frame described above, the exact patch of $P$ is
\[
\Big(\tfrac L4+\tfrac{L}{L_P}X_3(\z)\,,\ \ \tfrac{iL}{2}+\tfrac{L}{L_P}\,e^{i\pi/4}\,i\big(H(\z)-\overline{G(\z)}\big)\Big)\,,\quad \z\in\D\,,
\]
where the last two coordinates $(y,z)$ are written as the complex number $y+iz$ and $X_3$ is given by \eqref{eq-height} with $\theta=90^\circ$. We evaluated this parametrization on a polar grid of $720\times2000$ points and projected each point onto the nodal surface along its gradient. Table~\ref{tab-nodal} collects the results.

\begin{table}[htbp]
\centering
\begin{tabular}{lcc}
\toprule
 & exact $P$ & nodal $P$\\
\midrule
normal distance to the exact patch, maximum & -- & $0.012\,L$\\
normal distance to the exact patch, root mean square & -- & $0.006\,L$\\
mean curvature on the patch, range & $0$ & $\pm1.28/L$\\
mean curvature on the patch, root mean square & $0$ & $0.61/L$\\
Gaussian curvature at the centre of the patch & $-18.60/L^2$ & $-39.48/L^2$\\
Gaussian curvature at the flat points & $0$ & $0$\\
\bottomrule
\end{tabular}
\caption{The exact $P$ patch and the nodal surface $\cos(2\pi x/L)+\cos(2\pi y/L)+\cos(2\pi z/L)=0$. Distances and root mean squares are numerical and weighted by the area of the exact patch.}\label{tab-nodal}
\end{table}

The two values of the Gaussian curvature at the centre are exact: $-4\mathbf K'^2/L^2$ by \eqref{eq-Kphys}, and $-(2\pi/L)^2$ for the nodal surface, which near $(L/4,0,L/2)$ is the graph $x-L/4=\tfrac{\pi}{L}\big((z-L/2)^2-y^2\big)+\cdots$. Hence the nodal surface stays within about one per cent of the lattice parameter from the exact one, but at the points where the normal is parallel to a cube edge its Gaussian curvature is $\pi^2/\mathbf K'^2\approx2.12$ times the exact value. The range $\pm1.28/L$ of its mean curvature is the value $\pm2\pi/(2\sqrt6\,L)$ mentioned in the Introduction.
\par\smallskip
Finally, by Theorems~\ref{thm-ctc} and~\ref{thm-three} each patch is the graph of $u=X_3\circ f_\mu^{-1}$ over $f_\mu(\D)$. The exact surfaces can therefore be sampled over a planar grid by inverting $f_\mu$ numerically, each point of the image having a single preimage. The singular values of the differential of $f_\mu$ are $|H'|(1\pm|\omega|)$; their ratio is bounded by the constant $K$ of Section~\ref{sec-family}, but both diverge at the flat points, and a numerical implementation must account for this variation of scale.

\section*{Acknowledgements}
The original preparation of this manuscript was assisted by the language models Claude Opus~5.5 and Claude Fable~5.2 (Anthropic). OpenAI ChatGPT assisted with a mathematical and editorial revision.
% AUTHOR CHECK: confirm the model names and the final disclosure wording before submission.
% AUTHOR CHECK: the computations of Section 4 require the author's independent verification.

\end{document}